\documentclass[12pt]{amsart}
\usepackage{amsfonts,amsmath,amssymb,amsthm,latexsym}
\usepackage{amscd,esint}
\usepackage[plainpages=false]{hyperref}
\usepackage{appendix}
\usepackage{graphicx}
\usepackage{float}
\usepackage{subfigure}
\usepackage{xcolor}
\usepackage{enumitem}
\hypersetup{
  hidelinks,
  pdfpagemode=UseOutlines,
  bookmarksopen=true,
  bookmarksopenlevel=3,
  pdftitle={Interior regularity of W\textasciicircum{2,p} solutions
    to the complex Monge--Amp\`ere equation},
  pdfauthor={Jiaxiang Wang, Wenlong Wang and Bin Zhou}
}

\numberwithin{equation}{section}

\newcommand{\cL}{\mathcal{L}}

\newcommand{\cU}{\mathcal{U}}

\newcommand{\longrightharpoonup}{\mathrel{\relbar\joinrel\rightharpoonup}}

\newcommand{\bC}{\mathbb{C}}
\newcommand{\bR}{\mathbb{R}}

\newcommand{\p}{\partial}
\newcommand{\ol}{\overline}

\newcommand{\eps}{\varepsilon}

\newcommand{\Om}{\Omega}

\newtheorem{prop}{Proposition}[section]
\newtheorem{theo}[prop]{Theorem}
\newtheorem{lem}[prop]{Lemma}

\newtheorem{rem}[prop]{Remark}

\DeclareMathOperator{\re}{Re}

\allowdisplaybreaks
\hypersetup{hidelinks,
  pdftitle={Interior regularity of W\textasciicircum\{2,p\} solutions
    to the complex Monge--Amp\`ere equation},
  pdfauthor={Jiaxiang Wang, Wenlong Wang and Bin Zhou}}

\title{Interior regularity of $W^{2,p}$ solutions\\
  to the complex Monge--Amp\`ere equation}

\author[J. Wang]{Jiaxiang Wang}
\address{School of Mathematical Sciences and LPMC,
Nankai University, Tianjin 300071,
People's Republic of China}
\email{wangjx\_manifold@126.com}

\author[W. Wang]{Wenlong Wang}
\address{School of Mathematical Sciences and LPMC,
Nankai University, Tianjin 300071,
People's Republic of China}
\email{wangwl@nankai.edu.cn}

\author[B. Zhou]{Bin Zhou}
\address{School of Mathematical Sciences,
Peking University, Beijing 100871,
People's Republic of China}
\email{bzhou@pku.edu.cn}

\thanks{Jiaxiang Wang was partially supported by the National Natural
Science Foundation of China (Grant Nos.~12401068 and 12571060).
Wenlong Wang was partially supported by the National Natural Science
Foundation of China (Grant Nos.~12471054 and 12001292) and the
Fundamental Research Funds for the Central Universities, Nankai
University (Grant No.~050-63263075).
Bin Zhou was partially supported by the National Key R\&D Program
of China (Grant No.~2023YFA009900) and the National Natural Science
Foundation of China (Grant No.~12271008).}
\date{}
\subjclass[2020]{32W20, 35B65, 32U05}
\keywords{Complex Monge--Amp\`ere equation, interior regularity,
critical Sobolev exponent, H\"older estimates, monotonicity formula}

\begin{document}
\begin{abstract}
Let $u\in W^{2,p}_{\mathrm{loc}}$ be a locally bounded plurisubharmonic
solution of the complex Monge--Amp\`ere equation
$\det H_{\mathbb C}u=f>0$ in the Bedford--Taylor sense.
For $f\in C^{1,1}_{\mathrm{loc}}$ and $p=n(n-1)$, we prove an interior
$C^{2,\alpha_0}$ estimate for some $\alpha_0>0$. This extends the
theorem of B{\l}ocki and Dinew~\cite{BD} to the critical exponent
and answers a question of Collins~\cite[Problem~10]{AIM16}.
Under weaker assumptions on $f$, we obtain H\"older estimates for
$u$ when $n-1<p<2(n-1)$ and for $Du$ when $2(n-1)<p<n(n-1)$.
At $p=2(n-1)$, the modulus of continuity of $u$ is bounded by
$Cr(\log\frac{1}{r})^{1-\frac{1}{p}}$ for small $r$.
Both proofs use a mean value inequality for subsolutions of the
linearized equation. We derive this inequality from a monotonicity
formula.
\end{abstract}

\maketitle

\section{Introduction}

Let $\Om\subset\bC^n$ be a domain, $n\ge2$. We consider the complex
Monge--Amp\`ere equation
\begin{equation}\label{eq:cma}
  \det H_{\mathbb C}u=f \qquad\text{in }\Om,
\end{equation}
where $f>0$, $u$ is plurisubharmonic (psh), and
$H_{\bC}u=(u_{i\bar j})$.
For locally bounded $u$, we understand \eqref{eq:cma} in the
Bedford--Taylor sense~\cite{BT76}, i.e., $\operatorname{MA}(u)=f\,dx$,
with $\operatorname{MA}(u)=\det H_{\bC}u\,dx$ for smooth $u$.
For $u\in W^{2,n}_{\mathrm{loc}}(\Om)$, we also consider
\eqref{eq:cma} in the almost everywhere sense.
We write $B_r=B_r(0)$ and use $\Delta$ for the real Laplacian,
so that $\Delta u=4\sum_i u_{i\bar i}$.
We study the interior regularity of $u$ under the assumption
$u\in W^{2,p}_{\mathrm{loc}}(\Om)$.

We first recall the real case. For $n\ge3$, Pogorelov~\cite{Pog78}
constructed a convex Aleksandrov solution of $\det D^2v=1$ in the
slab $\bR^{n-1}\times(-a,a)$ for some $a>0$. This solution has the form
\[
  v(x',x_n)=\left|x'\right|^{2-\frac{2}{n}}\psi(x_n),
  \qquad x'=(x_1,\ldots,x_{n-1}),
\]
where $\psi$ is smooth and positive on $(-a,a)$. The Hessian of $v$ blows up like $|x'|^{-\frac{2}{n}}$
near the $x_n$-axis, so $v\in W^{2,p}_{\mathrm{loc}}$ precisely for
$1\le p<\frac{n(n-1)}{2}$.

For positive $g\in C^{1,1}_{\mathrm{loc}}$, Urbas~\cite{Urbas88} proved an
interior $C^{1,1}$ estimate for convex $W^{2,p}$ solutions of
$\det D^2v=g$ when $p>\frac{n(n-1)}{2}$. Collins and Mooney~\cite[Theorem~1.1 and Section~5]{CM17}
extended this estimate to $p=\frac{n(n-1)}{2}$ by proving strict convexity.

For the complex equation \eqref{eq:cma}, B{\l}ocki \cite{Blo97} constructed
the analogous example
\begin{equation*}
  u(z',z_n)=\frac{n}{n-1}|z'|^{2-\frac{2}{n}}\left(1+|z_n|^2\right),
  \qquad z'=(z_1,\ldots,z_{n-1}).
\end{equation*}
Its density $f=(1+|z_n|^2)^{n-2}$ is smooth and positive.
The Laplacian of $u$ is unbounded near the $z_n$-axis, although
$u\in W^{2,p}_{\mathrm{loc}}(\mathbb C^n)$ for every $1\le p<n(n-1)$. Later, B{\l}ocki and Dinew \cite{BD} proved that if
$f\in C^{1,1}_{\mathrm{loc}}(\Om)$ is positive and
$u\in W^{2,p}_{\mathrm{loc}}(\Om)$ for some $p>n(n-1)$,
then $u\in C^{1,1}_{\mathrm{loc}}(\Om)$. For nonnegative psh solutions of \eqref{eq:cma} with $f\ge1$,
Dinew and Dinew~\cite{DD16} showed that $\{u=0\}$ contains no
complex analytic curve if $u\in C^{1,\alpha}_{\mathrm{loc}}(\Om)$
for some $\alpha>1-\frac{2}{n}$. Collins and Mooney~\cite[Theorem~1.2]{CM17}
obtained the same conclusion for continuous solutions with
$\Delta u\in L^{n(n-1)}_{\mathrm{loc}}(\Om)$.

For $f\equiv1$, Collins~\cite[Problem~10]{AIM16} asked whether
$\Delta u\in L^{n(n-1)}_{\mathrm{loc}}(\Om)$ implies that $u$ is smooth.
By the interior estimates for the Laplacian, this assumption implies
$u\in W^{2,n(n-1)}_{\mathrm{loc}}(\Om)$. The following theorem
therefore answers his question.

\begin{theo}\label{main}
Let \(u\in W^{2,n(n-1)}(B_3)\) be a psh function satisfying \eqref{eq:cma} almost everywhere in \(B_3\). Suppose that $f\in C^{1,1}(B_3)$ and
$f\ge\lambda>0$ in $B_3$. Then $u\in C^{2,\alpha_0}(B_1)$ and
\[
  \left\|u\right\|_{C^{2,\alpha_0}(B_1)}
  \le C\Bigl(n,\lambda^{-1},\left\|u\right\|_{W^{2,n(n-1)}(B_3)},\left\|f\right\|_{C^{1,1}(B_3)}\Bigr),
\]
where $\alpha_0\in(0,1)$ depends only on the same quantities as $C$.
If, in addition, $f\in C^\infty(B_3)$, then standard elliptic regularity yields $u\in C^\infty(B_3)$.
\end{theo}
 
We note that the hypotheses of Theorem \ref{main} imply that \(u\) is locally bounded. Indeed, by the Sobolev embedding and Morrey's inequality, \(u\in W^{2,n}(B_3)\) implies that \(u|_{\partial B_r}\in C^{0,\frac{1}{2n}}(\partial B_r)\) for almost every \(r\in(2,3)\). Since \eqref{eq:cma} holds almost everywhere, local boundedness
follows by approximation and comparison with the continuous psh
solution of \eqref{eq:cma} in $B_r$ with boundary data $u|_{\p B_r}$.

Without a Sobolev assumption on $u$, solutions may have severe
singularities even when $f\equiv1$. For $n\ge3$, He \cite{He12}
constructed an entire solution which is not locally Lipschitz.
For every $n\ge2$, the first two authors \cite{WW2} constructed a bounded
solution which is discontinuous almost everywhere and nowhere classically
differentiable, as well as a continuous solution whose distributional
Laplacian has a nonzero singular part.

The classical Sobolev embedding in $\bR^{2n}$ gives the H\"older
exponent $2-\frac{2n}{p}$ for $u$ if $n<p<2n$ and $1-\frac{2n}{p}$
for $Du$ if $p>2n$. For solutions of \eqref{eq:cma}, the next theorem
replaces $2n$ by $2(n-1)$ in these exponents under weaker assumptions
on $f$ than in Theorem~\ref{main}.

\begin{theo}\label{thm:sobolev}
Let $u\in W^{2,p}(B_3)$ be a locally bounded psh solution
of \eqref{eq:cma} in $B_3$.
\begin{enumerate}[label=\textup{(\roman*)}, leftmargin=*, widest=iii]
\item
Let $n-1<p<2(n-1)$ and set $\alpha=2-\frac{2(n-1)}{p}$.
If $f^{\frac{1}{n}}\in C^{0,\alpha}(B_3)$, then
\[
  \left\|u\right\|_{C^{0,\alpha}(B_1)}
  \le C_{n,p}\Bigl(
    \left\|u\right\|_{W^{2,p}(B_3)}
    +\big[f^{\frac{1}{n}}\big]_{C^{0,\alpha}(B_3)}
  \Bigr).
\]

\item Suppose that $p=2(n-1)$ and $f^{\frac{1}{n}}$ is Lipschitz on $B_3$.
Then, for $x,y\in B_1$ with $0<r=|x-y|\le \frac{1}{2}$,
\[
  \left|u(x)-u(y)\right|
  \le C_n\Bigl(
    \left\|u\right\|_{W^{2,p}(B_3)}
    +\big\|D\big(f^{\frac{1}{n}}\big)\big\|_{L^\infty(B_3)}
  \Bigr)
  r\left(\log\frac{1}{r}\right)^{1-\frac{1}{p}}.
\]

\item
Let $n\ge3$, $2(n-1)<p<n(n-1)$ and $\beta=1-\frac{2(n-1)}{p}$.
If $f^{\frac{1}{n}}\in C^{1,\beta}(B_3)$, then
\[
  \left\|u\right\|_{C^{1,\beta}(B_1)}
  \le C_{n,p}\Bigl(
    \left\|u\right\|_{W^{2,p}(B_3)}
    +\big[D\big(f^{\frac{1}{n}}\big)\big]_{C^{0,\beta}(B_3)}
  \Bigr).
\]
\end{enumerate}
\end{theo}

\begin{rem}\label{rem:little-o}
The proof of Theorem~\ref{thm:sobolev} also gives the following estimates
under the assumptions of \textup{(i)}, \textup{(ii)} and \textup{(iii)},
respectively. For each fixed solution $u$, the estimates hold uniformly
for $x,y\in B_1$ as $r=|x-y|\to0$.
\begin{align*}
  \textup{(i)}\qquad &\left|u(x)-u(y)\right|=o\left(r^\alpha\right),\\
  \textup{(ii)}\qquad &\left|u(x)-u(y)\right|=o\left(r\left(\log\frac{1}{r}\right)^{1-\frac{1}{p}}\right),\\
  \textup{(iii)}\qquad &\left|Du(x)-Du(y)\right|=o\left(r^\beta\right).
\end{align*}
\end{rem}

In \cite{WZ}, the first and third authors proved monotonicity formulae
for the complex Hessian equations and asked whether one could use them
to obtain interior regularity estimates as in the real case. In Section~\ref{sec:comparison}, we prove a variant of the
monotonicity formula in \cite[Theorem~1.1]{WZ} for nonnegative
subsolutions of the linearized equation. Applying it to a capacitary potential, we obtain a mean value
inequality with a measure satisfying the quadratic growth estimate
\eqref{eq:measure-growth}. By linearizing at smooth approximations
of $u$, we deduce Lemma~\ref{lem:comparison}, which we use in both
proofs to compare $u$ with its mollifications $u_\eps$.

For Theorem~\ref{main}, we use the monotonicity formula a second time.
In Section~\ref{sec:energy}, we combine it with an energy inequality
for $\Delta u$ to obtain the superlevel set estimates in
Lemma~\ref{lem:energy}. In Section~\ref{sec:critical}, these estimates
and the weighted Sobolev inequality of Chiarenza and Frasca~\cite{CF}
give the recurrence relation \eqref{eq:recurrence}. To choose the initial
level independently of $u$, we estimate $u_\eps-u$ at different scales
in Lemma~\ref{lem:initial-tail}. By iteration, we obtain a local $L^q$
bound for $\Delta u$ with $q>n(n-1)$. Theorem~\ref{main} then follows
from the result of B{\l}ocki and Dinew~\cite{BD} and the Evans--Krylov
estimate.

In Section~\ref{sec:holder}, we use the estimates of
Section~\ref{sec:comparison} to prove Theorem~\ref{thm:sobolev} and
Remark~\ref{rem:little-o}. The quadratic growth in \eqref{eq:measure-growth}
gives the extra factor $r^{\frac{2}{p}}$ in \eqref{meas} and hence
the stated H\"older exponents. Estimating first differences of $u_\eps$
gives the logarithmic factor in \textup{(ii)}.

\subsection*{Development of the results and use of AI}

We began studying the critical regularity problem in 2023.
In earlier unpublished work, we proved Theorem~\ref{main} for
$n=2$ via a partial Legendre transform, assuming small gradient
energy associated with the anti-diagonal $\mathrm S^1$-action. We also obtained an energy estimate for
$\log\Delta u$.

The second author suggested combining this energy estimate
with a variant of the monotonicity formula proved by the first
and third authors in \cite{WZ}. For Theorem~\ref{thm:sobolev},
we also proposed using the same monotonicity formula.

We used GPT-6 Astra to assist with certain technical details
in the proofs and to improve the exposition. We take full
responsibility for the content of the manuscript.

\section{A monotonicity formula and a mean value inequality}\label{sec:comparison}

Fix a nonnegative radial function $\rho\in C_c^\infty(B_1)$ depending
only on $n$, with $\rho>0$ on $B_{\frac{3}{4}}$ and $\int_{B_1}\rho\,dx=1$.
For $\eps>0$, let
$$
  \Om_\eps=\left\{z\in\Om:\operatorname{dist}(z,\p\Om)>\eps\right\},\qquad
  \rho_\eps(z)=\eps^{-2n}\rho\left(\frac{z}{\eps}\right).
$$
We write $u_\eps=u*\rho_\eps$ in $\Om_\eps$. If $u$ is subharmonic,
then $u_\eps$ decreases pointwise to $u$ as $\eps\to0$.

For a psh function $u$ in $\Om$ with $u_{i\bar j}\in L^1_{\mathrm{loc}}(\Om)$,
let $U=(U^{i\bar j})$ be the cofactor matrix of $H_{\bC}u$. We write
$$
  \cL_u v=\sum_{i,j}U^{i\bar j}v_{i\bar j},\qquad
  \cU=\sum_i U^{i\bar i}=\cL_u|z|^2.
$$
In what follows, we use the same notation $U$ and $\cU$
when $u$ is replaced by another function. For smooth $u$, commutation
of mixed derivatives gives
$$
  \sum_i\partial_i U^{i\bar j}=0,\qquad
  \sum_j\partial_{\bar j}U^{i\bar j}=0.
$$
For $|V|\cU\in L^1_{\mathrm{loc}}(\Om)$, we write $\cL_u V\ge0$
in the sense of distributions if
$$
  \int_\Om V\cL_u\eta\,dx\ge0
  \qquad\text{for all }0\le\eta\in C_c^\infty(\Om).
$$

The following monotonicity formula is a variant of the one proved by
the first and third authors~\cite[Theorem~1.1]{WZ}. It gives the
factor $r^2$ in \eqref{eq:measure-growth} and the factor $t^2$
in \eqref{growth}.

\hypersetup{bookmarksdepth=3}
\begin{lem}\label{lem:weighted-monotonicity}
\leavevmode\pdfbookmark[2]{Lemma \ref*{lem:weighted-monotonicity}. Monotonicity formula}{s2.monotonicity}
Let $V\ge0$ satisfy $V\cU\in L^1_{\mathrm{loc}}(\Om)$ and
$\cL_u V\ge0$ in $\Om$ in the sense of distributions.
Then for $B_R(y)\Subset\Om$ and $0<r<R$, we have
$$
  \frac{1}{r^2}\int_{B_r(y)}V\cU\,dx
  \le \frac{1}{R^2}\int_{B_R(y)}V\cU\,dx.
$$
\end{lem}

\begin{proof}
Since $U\ge0$ a.e., $|VU^{i\bar j}|\le V\cU\in L^1_{\mathrm{loc}}(\Om)$.
By definition,
$$
  \sum_{i,j}\partial_i\partial_{\bar j}\big(VU^{i\bar j}\big)\ge0
  \qquad\text{in the sense of distributions in }\Om.
$$
For $\eps>0$, let
$$
  T_\eps^{i\bar j}(z)
  =\int_{B_\eps(z)} V(w)U^{i\bar j}(w)\rho_\eps(z-w)\,dw,
  \qquad z\in\Om_\eps.
$$
Then
$$
  T_\eps\ge0,\qquad
  \sum_{i,j}\partial_i\partial_{\bar j}T_\eps^{i\bar j}\ge0
  \qquad\text{in }\Om_\eps.
$$
Take $\eps$ so small that $B_R(y)\Subset\Om_\eps$.
For $0<t\le R$, multiplying the last inequality
by $t^2-|z-y|^2$ and integrating by parts twice over $B_t(y)$,
we obtain
$$
 \int_{B_t(y)}\operatorname{tr} T_\eps\,dx
 \le\frac{1}{2t}\int_{\partial B_t(y)}
       \sum_{i,j}T_\eps^{i\bar j}\,\overline{(z_i-y_i)}(z_j-y_j)\,d\sigma
 \le\frac{t}{2}\int_{\partial B_t(y)}\operatorname{tr} T_\eps\,d\sigma .
$$
In fact, the boundary term in the first integration by parts vanishes.
In the second one we use $|z-y|=t$ and the fact that the largest
eigenvalue of $T_\eps$ is at most its trace. Since
\[
 \frac{d}{dt}\int_{B_t(y)}\operatorname{tr}T_\eps\,dx
 =\int_{\partial B_t(y)}\operatorname{tr}T_\eps\,d\sigma,
\]
it follows that
\[\frac{d}{dt}\left(\frac{1}{t^2}\int_{B_t(y)}
\operatorname{tr}T_\eps\,dx\right)\ge0.\]
Integrating from $r$ to $R$ and letting $\eps\to0$, we obtain
the result, since $\operatorname{tr}T_\eps\to V\cU$ in $L^1(B_R(y))$.
\end{proof}

We now apply Lemma~\ref{lem:weighted-monotonicity} to a capacitary
potential to prove the following mean value inequality for
subsolutions of the linearized equation.

\begin{lem}\label{lem:estimate}
\leavevmode\pdfbookmark[2]{Lemma \ref*{lem:estimate}. Mean value inequality}{s2.meanvalue}
Let $v$ be smooth and strictly psh in a neighborhood of $\ol B_{3R}(x)$.
Let $\cL_v$ be the linearized Monge--Amp\`ere operator at $v$.
Suppose that $\varphi \in C^2(B_{3R}(x))$ satisfies $\cL_v\varphi \ge 0$
in $B_{3R}(x)$ and $\varphi(x) > 0$. Then there exists a positive measure
$\omega$ supported in $\ol B_{2R}(x) \setminus B_{\frac{3R}{2}}(x)$ such that
\begin{equation}\label{eq:measure-growth}
  \omega(\bC^n)\le 9,\qquad
  \omega(B_r(z)) \le C_n\frac{r^2}{R^2}
  \qquad\text{for every }z \in \bC^n\text{ and }r > 0,
\end{equation}
and
\[
  \varphi(x) \le C_n\int_{\ol B_{2R}(x)}\varphi_+\,d\omega.
\]
\end{lem}

\begin{proof}
\let\savedSquare\qedsymbol\renewcommand{\qedsymbol}{\hyperref[lem:estimate]{\savedSquare}}
By the maximum principle, there exists $y\in\p B_{\frac{7R}{4}}(x)$
such that $\varphi(y)\ge\varphi(x)$. Choose $a\in B_{\frac{R}{4}}(y)$
such that
\[
  \left(\frac{R}{4}-|a-y|\right)^2\varphi(a)
  =\max_{z\in\ol B_{\frac{R}{4}}(y)}
    \left(\frac{R}{4}-|z-y|\right)^2\varphi(z).
\]
Let $4s=\frac{R}{4}-|a-y|$. Since $\frac{R}{4}-|z-y|\ge2s$ for
$z\in\ol B_{2s}(a)$, we have
\begin{equation}\label{eq:choice-of-ball}
  \left(\frac{R}{4}\right)^2\varphi(x)\le(4s)^2\varphi(a),
  \qquad \sup_{\ol B_{2s}(a)}\varphi_+\le4\varphi(a).
\end{equation}
Moreover, $\ol B_{3s}(a)\subset B_{\frac{R}{4}}(y)
\subset B_{2R}(x)\setminus B_{\frac{3R}{2}}(x)$.

\leavevmode\pdfbookmark[3]{The capacitary potential}{s2.capacity}
Choose a ball $B$ centered at $a$ such that
$\ol B\subset B_s(a)$ and $\varphi>\frac{\varphi(a)}{2}$ on $\ol B$.
Among all real-valued $V\in W^{1,2}_0(B_{3s}(a))$ with $V\ge1$ a.e. on
$B$, choose one minimizing
\[
  \int_{B_{3s}(a)}\sum_{i,j}U^{i\bar j}V_iV_{\bar j}\,d\xi.
\]
Since $\cL_v$ is uniformly elliptic on $\ol B_{3s}(a)$, the minimizer
exists and is unique. Denote the minimum by $E$. By the Poincar\'e
inequality, $E>0$. By truncation, $0\le V\le1$ and $V=1$ a.e. on $B$.

Let $\ell\in\bR$ and let $\psi\in C^2(\ol B_{3s}(a),\bR)$ satisfy
$\psi=0$ on $\p B_{3s}(a)$ and $\psi\ge\ell$ on $B$. For $t>0$,
\[
  V+t(\psi-\ell V)=1+t(\psi-\ell)\ge1\qquad\text{a.e. on }B.
\]
Differentiating the energy at $t=0^+$ and using
$\sum_i\p_i U^{i\bar j}=0$, we obtain
\begin{equation}\label{eq:variation}
  \ell E\le\re\int_{B_{3s}(a)}\sum_{i,j}U^{i\bar j}V_i\psi_{\bar j}\,d\xi
  =-\int_{B_{3s}(a)}V\cL_v\psi\,d\xi.
\end{equation}
Taking $\ell=0$ and testing \eqref{eq:variation} with $\pm\psi$ for
$\psi\in C_c^\infty(B_{3s}(a)\setminus\ol B)$, we have
$\cL_v V=0$ in $B_{3s}(a)\setminus\ol B$ in the sense of distributions.

\leavevmode\pdfbookmark[3]{Quadratic growth of the measure}{s2.growth}
Set
\[
  d\omega=\frac{1}{R^2E}
    \chi_{B_{2s}(a)\setminus B_{\frac{3s}{2}}(a)}V\cU\,d\xi.
\]
Taking $\psi(\xi)=|\xi-a|^2-9s^2$ and $\ell=-9s^2$ in \eqref{eq:variation}, we get
\[
  \int_{\ol B_{2R}(x)}d\omega
  \le\frac{1}{R^2E}\int_{B_{3s}(a)}V\cU\,d\xi
  \le\frac{9s^2}{R^2}\le9.
\]
For $r\ge\frac{s}{8}$, $\omega(B_r(z))\le\frac{9s^2}{R^2}\le C_n\frac{r^2}{R^2}$.
For $0<r<\frac{s}{8}$, we may assume that $B_r(z)$ meets
$B_{2s}(a)\setminus B_{\frac{3s}{2}}(a)$. Take $z_0$ in their intersection.
Since
\[
  B_r(z)\subset B_{2r}(z_0)\subset B_{\frac{s}{4}}(z_0)
  \Subset B_{3s}(a)\setminus\ol B,
\]
Lemma~\ref{lem:weighted-monotonicity} gives
\[
  \omega(B_r(z))
  \le\frac{1}{R^2E}\int_{B_{2r}(z_0)}V\cU\,d\xi
  \le\frac{64r^2}{s^2R^2E}\int_{B_{\frac{s}{4}}(z_0)}V\cU\,d\xi
  \le C_n\frac{r^2}{R^2}.
\]
This proves \eqref{eq:measure-growth}.

Choose $0\le\eta\le1$ in $C_c^\infty(B_{2s}(a))$ such that
$\eta=1$ on $B_{\frac{3s}{2}}(a)$ and $s|D\eta|+s^2|D^2\eta|\le C_n$.
For $\delta>0$, let
\[
  w_\delta=\frac{\varphi+\sqrt{\varphi^2+\delta^2}}{2}.
\]
Since $w_\delta$ is convex and increasing in $\varphi$, $\cL_v w_\delta\ge0$. By Cauchy's inequality,
\[
  -\cL_v(\eta^2w_\delta^2)
  \le\left(8\sum_{i,j}U^{i\bar j}\eta_i\eta_{\bar j}
                     -\cL_v(\eta^2)\right)w_\delta^2
  \le\frac{C_n}{s^2}\chi_{B_{2s}(a)\setminus B_{\frac{3s}{2}}(a)}\,\cU w_\delta^2.
\]
Since $\eta^2w_\delta^2\ge\frac{\varphi(a)^2}{4}$ on $B$, taking
$\psi=\eta^2w_\delta^2$ in \eqref{eq:variation} gives
\[
  \frac{\varphi(a)^2}{4}E
  \le-\int_{B_{3s}(a)}V\cL_v(\eta^2w_\delta^2)\,d\xi
  \le C_n\frac{R^2E}{s^2}\int_{\ol B_{2R}(x)}w_\delta^2\,d\omega.
\]
Dividing by $E$, letting $\delta\to0$ and using \eqref{eq:choice-of-ball}, we obtain
\[
  \varphi(a)^2
  \le C_n\frac{R^2}{s^2}\int_{\ol B_{2R}(x)}\varphi_+^2\,d\omega
  \le C_n\frac{R^2}{s^2}\varphi(a)\int_{\ol B_{2R}(x)}\varphi_+\,d\omega.
\]
Since $\varphi(a)>0$, it follows from \eqref{eq:choice-of-ball} that
\[
  \varphi(x)\le256\frac{s^2}{R^2}\varphi(a)
  \le C_n\int_{\ol B_{2R}(x)}\varphi_+\,d\omega.\qedhere
\]
\end{proof}

\begin{lem}\label{lem:comparison}
\leavevmode\pdfbookmark[2]{Lemma \ref*{lem:comparison}. Comparison with a smooth subsolution}{s2.comparison}
Let $u$ be a locally bounded psh solution of \eqref{eq:cma} in $\Om$
and suppose that $h=f^{\frac{1}{n}}$ is positive and continuous in $\Om$.
Let $B_{3R}(x)\Subset\Om$. If $w$ is smooth and psh in $B_{3R}(x)$
and $\det H_{\bC}w\ge f$ there, then there exists a nonnegative
measure $\omega$ supported in $\ol B_{2R}(x)\setminus B_{\frac{3R}{2}}(x)$
satisfying \eqref{eq:measure-growth} such that
\[
  w(x)-u(x)\le C_n\int_{\ol B_{2R}(x)}(w-u)_+\,d\omega.
\]
\end{lem}

\begin{proof}
\let\savedSquare\qedsymbol\renewcommand{\qedsymbol}{\hyperref[lem:comparison]{\savedSquare}}
\leavevmode\pdfbookmark[3]{Decreasing approximation}{s2.approximation}
Choose $3R<a<b$ such that $B_b(x)\Subset\Om$. By
\cite[Main Theorem]{GLZ},
\begin{equation}\label{eq:det-mollification}
  \bigl(\det H_{\bC}u_\eps\bigr)^{\frac{1}{n}}
  \ge h*\rho_\eps\qquad\text{in }\Om_\eps.
\end{equation}
Take $0<3\delta_1<\min_{\ol B_a(x)}h$ and set
$\delta_{j+1}=\frac{\delta_j}{4}$. Choose a decreasing sequence $\eps_j\to0$ such that
\[
  \ol B_b(x)\subset\Om_{\eps_1},\qquad
  \left\|h*\rho_{\eps_j}-h\right\|_{L^\infty(B_a(x))}\le\delta_j.
\]
Let $h_j=h*\rho_{\eps_j}-2\delta_j$. Since
\[
  0<h-3\delta_j\le h_j\le h-\delta_j
  =h-4\delta_{j+1}\le h_{j+1}\qquad\text{on }\ol B_a(x),
\]
$h_j$ increases to $h$ uniformly on $\ol B_a(x)$.

By \cite{CKNS}, there exists a smooth strictly psh solution $v_j$ of
\[
  \begin{cases}
    \det H_{\bC}v_j=h_j^n &\text{in }B_a(x),\\
    v_j=u_{\eps_j} &\text{on }\p B_a(x).
  \end{cases}
\]
By \eqref{eq:det-mollification}, $\det H_{\bC}u_{\eps_j}\ge h_j^n$.
Since $h_j\le h_{j+1}$ and $u_{\eps_{j+1}}\le u_{\eps_j}$,
the comparison principle gives
\[
  u_{\eps_j}\le v_j,\qquad v_{j+1}\le v_j\qquad\text{in }B_a(x).
\]
Extend $v_j$ by $u_{\eps_j}$ to $B_b(x)\setminus B_a(x)$.
By the psh gluing lemma, $v_j$ is psh in $B_b(x)$. Thus $v_j$ decreases to a psh function $v\ge u$, with
$v=u$ on $B_b(x)\setminus B_a(x)$.
By the Bedford--Taylor convergence theorem~\cite{BT} and the
uniform convergence of $h_j$ to $h$, we have
\[
  \operatorname{MA}(v_j)\longrightharpoonup\operatorname{MA}(v)
  \quad\text{in }B_b(x),\qquad
  h_j^n\,dx\longrightarrow f\,dx
  \quad\text{in }B_a(x).
\]
Hence $\operatorname{MA}(v)=\operatorname{MA}(u)$ in
$B_b(x)\setminus\p B_a(x)$. Since $\operatorname{MA}(u)(\p B_a(x))=0$,
\[
  \operatorname{MA}(v)\ge\operatorname{MA}(u)\qquad\text{in }B_b(x).
\]
As $v=u$ near $\p B_b(x)$, the comparison principle gives $v\le u$.
Thus $v_j\to u$ in $B_a(x)$.

If $w(x)\le u(x)$, take $\omega=0$. Otherwise, fix
\hyperlink{s2.approximation.3}{$j$ sufficiently large} so that
\[
  0<w(x)-u(x)\le2\bigl(w(x)-v_j(x)\bigr).
\]
By the arithmetic--geometric mean inequality and $h_j \le h$, we have
\[
  \cL_{v_j} w \ge n h_j^{n - 1}\left(\det H_{\bC}w\right)^{\frac{1}{n}}
   \ge n h_j^n = \cL_{v_j} v_j\qquad\text{in }B_{3R}(x).
\]
Since $\ol B_{3R}(x)\subset B_a(x)$, we apply Lemma~\ref{lem:estimate}
with \hyperref[lem:estimate]{$v=v_j$} and $\varphi=w-v_j$ to obtain
\[
  w(x) - u(x) \le C_n\int_{\ol B_{2R}(x)}(w - v_j)_+\,d\omega
   \le C_n\int_{\ol B_{2R}(x)}(w - u)_+\,d\omega,
\]
where we used $v_j \ge u$ in the last inequality.
\end{proof}

\begin{lem}\label{lem:mollification}
\leavevmode\pdfbookmark[2]{Lemma \ref*{lem:mollification}. Mollification estimates}{s2.mollification}
Let $u$ be a locally bounded subharmonic function in $\Om$ with
$\Delta u\in L^1_{\mathrm{loc}}(\Om)$. For $z\in\Om_\eps$, we have
\begin{equation}\label{eq:mean}
  u_\eps(z)-u(z)
  =\int_0^\eps\frac{k_\eps(r)}{|\p B_r|}
       \left(\int_{B_r(z)}\Delta u(y)\,dy\right)\,dr,
\end{equation}
where
\[k_\eps(r)=\int_{B_\eps\setminus B_r}\rho_\eps(\xi)\,d\xi.\]
If $\omega$ is a finite nonnegative measure with compact support in
$\Om_\eps$, then
\begin{equation}\label{eq:mollification-measure}
  0\le\int_{\Om_\eps}(u_\eps-u)\,d\omega
  \le C_n\int_0^\eps r^{1-2n}\int_\Om
       \Delta u(y)\,\omega(B_r(y))\,dy\,dr.
\end{equation}
Moreover, for any $r>0$,
\begin{equation}\label{eq:ball-mass}
  \int_{\bC^n}\omega(B_r(y))\,dy
  =\int_{\bC^n}\int_{B_r(z)}dy\,d\omega(z)=|B_r|\,\omega(\bC^n).
\end{equation}
\end{lem}

\begin{proof}
For $z\in\Om_\eps$ and $0<a<b<\eps$, we have
\[
  \fint_{\p B_b(z)}u\,d\sigma-\fint_{\p B_a(z)}u\,d\sigma
  =\int_a^b\frac{1}{|\p B_r|}\int_{B_r(z)}\Delta u(y)\,dy\,dr.
\]
Indeed, we apply the divergence theorem to $u_\delta$ and let
$\delta\to0$, using $u_\delta\to u$ pointwise and
$\Delta u_\delta\to\Delta u$ in $L^1(B_\eps(z))$.
By subharmonicity, $\fint_{\p B_a(z)}u\,d\sigma\to u(z)$ as $a\to0$.
Hence
\begin{align*}
  u_\eps(z)-u(z)
  &=\int_{B_\eps}\rho_\eps(\xi)
    \left(\fint_{\p B_{|\xi|}(z)}u\,d\sigma-u(z)\right)d\xi\\
  &=\int_{B_\eps}\rho_\eps(\xi)\int_0^{|\xi|}
    \frac{1}{|\p B_r|}\int_{B_r(z)}\Delta u(y)\,dy\,dr\,d\xi.
\end{align*}
Changing the order of integration gives \eqref{eq:mean}.
Integrating \eqref{eq:mean} against $\omega$ and using $0\le k_\eps\le1$,
we obtain \eqref{eq:mollification-measure} by Tonelli's theorem.
The same theorem gives \eqref{eq:ball-mass}.
\end{proof}
\hypersetup{bookmarksdepth=2}

\section{Energy and superlevel set estimates}\label{sec:energy}

In this section and the next, we assume that $u$ satisfies the
hypotheses of Theorem~\ref{main}. We fix $M$ and $\Lambda$ such that
\[
  \|u\|_{W^{2,n(n-1)}(B_3)}\le M,\qquad
  \|f\|_{C^{1,1}(B_3)}\le\Lambda.
\]
In these sections, the constants depend only on $n$, $M$,
$\lambda^{-1}$ and $\Lambda$ unless otherwise indicated.

\subsection{An energy inequality for the Laplacian}\label{sec:laplacian}
By the concavity of $\log\det$, the left-hand side of the following
inequality is nonnegative. We shall need an estimate of this quantity
when the trace increases.
\begin{lem}\label{lem:matrix-trace}
Let $A$ and $B$ be positive definite Hermitian $n\times n$ matrices.
Then
$$
 \operatorname{tr}(A^{-1}B)-n-\log\frac{\det B}{\det A}
 \ge \frac{1}{2}\left(\log\frac{\operatorname{tr}B}{\operatorname{tr}A}\right)_+^2.
$$
Here $t_+=\max\{t,0\}$.
\end{lem}

\begin{proof}
Denote the eigenvalues of $A^{-\frac{1}{2}}BA^{-\frac{1}{2}}$ by
$e^{t_1},\ldots,e^{t_n}$, where $t_1\ge\cdots\ge t_n$.
Since $B\le e^{t_1}A$, we have
\[
  \sum_i\left(e^{t_i}-1-t_i\right)
  \ge e^{t_1}-1-t_1
  \ge\frac{1}{2}(t_1)_+^2
  \ge\frac{1}{2}\left(\log\frac{\operatorname{tr}B}{\operatorname{tr}A}\right)_+^2.
  \qedhere
\]
\end{proof}

We set
\[
  G=\frac{1}{4}\Delta u+c_0|z|^2+2.
\]
The quadratic term $c_0|z|^2$ will be used to compensate
for the second differences of $\log f$.

\begin{lem}\label{lem:limit-energy}
Let $u$ be as in Theorem~\ref{main}. There are positive constants
$c_0$ and $c$, depending only on $n$, $\lambda^{-1}$, $\Lambda$ and $M$,
such that $\log G\in W^{1,2}_{\mathrm{loc}}(B_3)$ and the following
inequality holds. If $\Phi\in C^2(\bR)$ is nondecreasing and convex
and both $\Phi'$ and $\Phi''$ are bounded,
then
\[
  \cL_u\Phi(G)\ge c\,\Phi'(G)\left|D\log G\right|^2
\]
in the sense of distributions, i.e., for any $0\le\eta\in C_c^\infty(B_3)$,
\begin{equation}\label{convex-energy}
 \int_{B_3}\Phi(G)\cL_u\eta\,dx
 \ge c\int_{B_3}\eta\,\Phi'(G)\left|D\log G\right|^2\,dx .
\end{equation}
In particular, $\cL_u G\ge0$ in distributions.
\end{lem}

\begin{proof}
For smooth $u$ one  can differentiate \eqref{eq:cma} twice and
 integrate by parts to get \eqref{convex-energy}.  For $u$ as in
Theorem~\ref{main} we use second differences. Since $u_\eps\to u$ in $W^{2,n(n-1)}_{\mathrm{loc}}(B_3)$,
H\"older's inequality gives
\[
  \det H_{\bC}u_\eps\longrightarrow\det H_{\bC}u=f
  \qquad\text{in }L^1_{\mathrm{loc}}(B_3).
\]
As $u$ is locally bounded and $u_\eps$ decreases to $u$,
the Bedford--Taylor convergence theorem~\cite{BT} then gives
$\operatorname{MA}(u)=f\,dx$.

The eigenvalues $\lambda_i$ of
$H_{\bC}u$ are  nonnegative and their product is at least $\lambda$.
Hence $U$ is positive definite a.e., with eigenvalues $\lambda_i^{-1}f$.
In particular,
\begin{equation}\label{algebra}
  \Delta u \ge 4n\lambda^{\frac{1}{n}}, \qquad
  c \le \cU \le C(\Delta u)^{n - 1}.
\end{equation}
Each cofactor is a sum of products of $n-1$ entries. Hence
$U_\eps^{i\bar j}\to U^{i\bar j}$ in $L^n_{\mathrm{loc}}(B_3)$,
where $U_\eps$ is the cofactor matrix of $H_{\bC}u_\eps$.
Applying the divergence identities of Section~\ref{sec:comparison}
to $U_\eps$ and passing to the limit, we obtain
$$
  \sum_i\partial_i U^{i\bar j}=0,\qquad
  \sum_j\partial_{\bar j}U^{i\bar j}=0
$$
in the sense of distributions.

Fix a sufficiently small $\tau>0$. For each of the $2n$ real coordinate
vectors $e$ and any function $w$ on $B_3$, write
\[
  \delta_{\pm e}w(x)=\frac{w(x\pm\tau e)-w(x)}{\tau},
  \qquad x\in B_{3-\tau}.
\]
The corresponding approximation of $G$ is
$$
  G_\tau(x)=\frac{1}{4\tau^2}\sum_e
    \big(u(x+\tau e)+u(x-\tau e)-2u(x)\big)+c_0|x|^2+2,
$$
for $x \in B_{3 - \tau}$. For fixed $\tau$ we have
$G_\tau \in W^{2, n(n - 1)}(B_{3 - \tau})$.
Integrating twice along the line through $x$ in the direction $e$
gives, for a.e. $x$,
$$
  \frac{u(x + \tau e) + u(x - \tau e) - 2u(x)}{\tau^2}
   = \int_{-1}^1\left(1-|s|\right)\,\partial_e^2u(x + s\tau e)\,ds,
$$
and hence $G_\tau \to G$ in $L^{n(n - 1)}_{\mathrm{loc}}(B_3)$ by the
continuity of translations in $L^{n(n - 1)}$.

For fixed $\tau$ and a.e. $x\in B_{3-\tau}$, equation~\eqref{eq:cma}
holds at $x$ and at $x\pm\tau e$ for every coordinate vector $e$.
At each such $x$, we apply Lemma~\ref{lem:matrix-trace} with
$A=H_{\bC}u(x)$ and $B=H_{\bC}u(x\pm\tau e)$. The contraction of $B - A$ with the cofactors of $A$ equals $f(x)(\operatorname{tr}(A^{-1}B) - n)$, and
\[
  \log\frac{\operatorname{tr}B}{\operatorname{tr}A}
   = \log\frac{\Delta u(x \pm \tau e)}{\Delta u(x)}
   = \tau\,\delta_{ \pm e}(\log\Delta u)(x).
\]
For $g=\log f$, the log-determinant terms corresponding to
the two shifts $x\pm\tau e$ in Lemma~\ref{lem:matrix-trace} satisfy
\[
\begin{aligned}
  &\log\frac{\det H_{\bC}u(x + \tau e)}{\det H_{\bC}u(x)}
  +\log\frac{\det H_{\bC}u(x - \tau e)}{\det H_{\bC}u(x)}\\
  \qquad = &\,g(x + \tau e) + g(x - \tau e) - 2g(x)\\
  \qquad = &\,\int_0^\tau\big(Dg(x + te) - Dg(x - te)\big) \cdot e\,dt\\
  \qquad \ge &\,-\|g\|_{C^{1, 1}(B_3)}\tau^2.
\end{aligned}
\]
Summing over the $2n$ coordinate directions and using
$\cL_u|x|^2 = \cU \ge c$ by \eqref{algebra} and $f \le \Lambda$, we get
\[
  c_0\,\cU + \frac{f(x)}{4\tau^2}\sum_e\big(g(x + \tau e) + g(x - \tau e) - 2g(x)\big)
   \ge c_0c - \frac{n}{2}\Lambda\|g\|_{C^{1, 1}(B_3)}.
\]

Since $\|g\|_{C^{1,1}(B_3)}\le C(n,\lambda^{-1},\Lambda)$, we can
choose $c_0$ depending only on $n$, $\lambda^{-1}$ and $\Lambda$
so that the right-hand side is at least one. Multiplying the inequalities in
Lemma~\ref{lem:matrix-trace} by $\frac{f(x)}{4\tau^2}$ and summing, we obtain
\begin{equation}\label{eq:discrete-trace}
  \cL_u G_\tau\ge 1+\frac{\lambda}{8}
    \sum_e\left[(\delta_e\log\Delta u)_+^2+(\delta_{-e}\log\Delta u)_+^2\right]
\end{equation}
for a.e. $x\in B_{3-\tau}$.

Fix $0\le\eta\in C_c^\infty(B_3)$ and a ball $B$ such that
$\operatorname{supp}\eta\subset B\Subset B_{3-\tau}$ for all sufficiently
small $\tau$. For each such $\tau$, we have
\[
  DG_\tau\in W^{1,n}(B)\subset L^{2n}(B)\subset L^4(B).
\]
Since $\Phi'$ and $\Phi''$ are bounded, the chain rule gives
\[
  D^2\Phi(G_\tau)
  =\Phi''(G_\tau)DG_\tau\otimes DG_\tau+\Phi'(G_\tau)D^2G_\tau
  \in L^2(B).
\]
Thus $\Phi(G_\tau) \in W^{2, 2}(B)$. As $|U^{i\bar j}| \le \cU \in L^2(B)$,
we can use the divergence identities for $U$ by approximation in
$W^{2, 2}(B)$. We obtain
\[
  \int_B\Phi(G_\tau)\cL_u\eta\,dx
   = \int_B\eta\,\cL_u\bigl(\Phi(G_\tau)\bigr)\,dx
   \ge \int_B\eta\,\Phi'(G_\tau)\cL_u G_\tau\,dx,
\]
where we used $\Phi'' \ge 0$ and the positivity of $U$.

Take $\Phi(t) = t$ and $\eta = 1$ near a compact set $F \subset B_3$.
Since $G_\tau \to G$ in $L^{n(n - 1)}(B)$ and $\cL_u\eta \in L^n(B)$,
$\int_B G_\tau\cL_u\eta\,dx$ is bounded independently of $\tau$.
By \eqref{eq:discrete-trace} we get an $L^2$ bound near $F$ for
$(\delta_{ \pm e}\log\Delta u)_+$.

Now $\delta_e(\log\Delta u)(x) = -\delta_{-e}(\log\Delta u)(x + \tau e)$.
For small $\tau$, $F + \tau e$ lies in the same neighborhood. This
bounds the negative part on $F$ as well.  Since $\Delta u$ has a
positive lower bound and belongs to $L^{n(n - 1)}(B_3)$, we have
$\log\Delta u \in L^2_{\mathrm{loc}}(B_3)$. The difference quotient
estimate gives $\log\Delta u \in W^{1, 2}_{\mathrm{loc}}(B_3)$.

For a general $\Phi$, we now pass to the limit. For each $e$,
$\delta_{ \pm e}\log\Delta u \to \pm \partial_e\log\Delta u$ in
$L^2_{\mathrm{loc}}(B_3)$.
Since $(a_+)^2+((-a)_+)^2=a^2$, the sum in \eqref{eq:discrete-trace}
converges to $|D\log\Delta u|^2$ in $L^1_{\mathrm{loc}}(B_3)$.

Choose a subsequence such that $G_\tau\to G$ a.e. in $B$. Then
$\Phi'(G_\tau)\to\Phi'(G)$ a.e. and $|\Phi'(G_\tau)|\le\|\Phi'\|_\infty$.
Moreover, $\Phi(G_\tau)\to\Phi(G)$ in $L^{n(n-1)}(B)$ since $\Phi$ is
Lipschitz. Using \eqref{eq:discrete-trace} in the integral inequality
for $G_\tau$ and letting $\tau\to0$, we obtain
$$
  \int_B\Phi(G)\cL_u\eta\,dx
  \ge\int_B\eta\Phi'(G)\left(1+\frac{\lambda}{8}|D\log\Delta u|^2\right)\,dx.
$$
Regarding $\log G$ as a function of $x$ and $\log\Delta u$,
we have by the Sobolev chain rule
\[
  D\log G=\frac{\Delta u}{4G}D\log\Delta u+\frac{2c_0 x}{G}.
\]
Since $\Delta u\le4G$ and $G\ge2$, we have
$\log G\in W^{1,2}_{\mathrm{loc}}(B_3)$ and
\[|D\log G|^2\le C\left(1+|D\log\Delta u|^2\right).\]
This gives \eqref{convex-energy} and, with $\Phi(t) = t$,
$\cL_u G \ge 0$ in the sense of distributions.
\end{proof}

\subsection{Superlevel set estimates}\label{sec:superlevel}
Let $d\nu = G^{(n - 1)^2}\cU\,dx$. It follows from \eqref{algebra} that
\[
 c\,G^{(n - 1)^2} \le \frac{d\nu}{dx} \le CG^{n(n - 1)}, \qquad
 \nu(B_3) \le C(1 + M^{n(n - 1)}).
\]
To estimate $\nu(B_r \cap \{G > 2K\})$ we  use
Lemma~\ref{lem:weighted-monotonicity} with $V = \Phi(G)$, where
\[
  \Phi(t) = (t - K)_+^{(n - 1)^2}, \qquad K \ge 0.
\]
To apply \eqref{convex-energy}, fix $H>K$ and replace $\Phi$ on $(H,\infty)$ by its tangent line at $H$. Smooth this function   by averaging
its values at $t - s$ with a smooth   nonnegative kernel of mass one
supported in $0 < s < \eps$.   The approximations are   nondecreasing,
convex and   bounded above by $\Phi$, with bounded first and   second
derivatives. Let  $\eps \to 0$ and then $H \to \infty$. Since
$G^{(n - 1)^2}\cU \in L^1(B_3)$, dominated convergence on the left
and Fatou's lemma on the right   give, for  $0 \le \eta \in C_c^\infty(B_3)$,
\[
  \int_{B_3}(G - K)_+^{(n - 1)^2}\cL_u\eta\,dx
   \ge c\int_{B_3 \cap \{G > K\}}\eta(G - K)^{n(n - 2)}\left|D\log G\right|^2\,dx.
\]
In particular, the nonnegativity of the right-hand side gives
\[\cL_u(G-K)_+^{(n-1)^2}\ge0\]
in the sense of distributions. When $n=2$, the one-sided
approximation gives the left derivative of $(t-K)_+$ at $t=K$, which is zero.
\begin{lem}\label{lem:energy}
Under the assumptions of Lemma~\ref{lem:limit-energy}, let
$0<r<R\le3$, $R-r\le1$ and $K\ge1$.
Then the following estimates hold.
\begin{enumerate}[label=\textup{(\roman*)}, wide=0pt,labelsep=\fontdimen2\font]
\item We have
\begin{equation}\label{tail-energy}
  \int_{B_r\cap\{G>2K\}}G^{n(n-2)}\left|D\log G\right|^2\,dx
  \le C\frac{\nu\left(B_R\cap\{G>K\}\right)}{(R-r)^2}.
\end{equation}
\item If $0\le\mu\le\chi_{B_r\cap\{G>2K\}}\nu$, then for
$x\in\bR^{2n}$ and $t>0$,
\begin{equation}\label{growth}
  \mu(B_t(x))
  \le C(R-r)^{-2}\nu\left(B_R\cap\{G>K\}\right)t^2.
\end{equation}
\end{enumerate}
By \eqref{algebra}, $G\ge 2+n\lambda^{\frac{1}{n}}>2$ a.e.
Thus for $K=1$ we may omit the restrictions $G>2K$ and $G>K$
in both estimates and take $\mu=\nu|_{B_r}$ in \eqref{growth}.
\end{lem}

\begin{proof}
To prove \eqref{tail-energy}, choose a smooth cut-off function $0\le\eta\le1$
supported in $B_R$, equal to one on $B_r$ and satisfying $|D^2\eta|\le C(R-r)^{-2}$.
On $\{G>2K\}$ we have
\[(G-K)^{n(n-2)}\ge c\,G^{n(n-2)},\]
while
\[|\cL_u\eta|\le C(R-r)^{-2}\cU.\]
Using these two inequalities in the estimate preceding the lemma, we obtain
\[
 \int_{B_r\cap\{G>2K\}}G^{n(n-2)}|D\log G|^2\,dx
 \le \frac{C}{(R-r)^2}\int_{B_R\cap\{G>K\}}G^{(n-1)^2}\cU\,dx.
\]

For \eqref{growth}, let $V=(G-K)_+^{(n-1)^2}$. We have shown that $\cL_u V\ge0$ in distributions.
We may assume that $B_t(x)$ meets $B_r$. Take $y$ in their intersection.
If $2t<R-r$, then $B_t(x)\subset B_{2t}(y)\subset B_{R-r}(y)\subset B_R$. On $\{G>2K\}$ we have
\[G^{(n-1)^2}\le 2^{(n-1)^2}V,\]
so Lemma~\ref{lem:weighted-monotonicity} gives
\[
\begin{aligned}
 \mu(B_t(x))
 &\le C\int_{B_{2t}(y)}V\cU\,dx
 \le\frac{Ct^2}{(R-r)^2}\int_{B_{R-r}(y)}V\cU\,dx\\
 &\le\frac{Ct^2}{(R-r)^2}\nu\left(B_R\cap\{G>K\}\right).
\end{aligned}
\]
For $2t\ge R-r$, the same bound follows from
\[\mu(B_t(x))\le\nu\left(B_R\cap\{G>K\}\right).\]
\end{proof}

\section{Critical regularity estimates}\label{sec:critical}

Throughout this section, let $p_*=n(n-1)$. We use the weighted
Sobolev inequality of Chiarenza and Frasca~\cite{CF} in the form
given by Krylov~\cite[Corollary~2]{Krylov}.

\begin{theo}\label{Chiarenza-Frasca}\cite{CF,Krylov}
Let $1<a<b\le 2n$ and $W\ge0$. If
$$
 \int_{B_r(x)}W^b\,dy\le M_0r^{2n-b}
 \quad\text{for all }x\in\bR^{2n},\ r>0,
$$
then for every compactly supported Lipschitz function $\psi$,
\begin{equation}\label{eq:weighted-sobolev}
 \int_{\bR^{2n}} W^a|\psi|^a\,dx
 \le C(n,a,b)M_0^{\frac{a}{b}}\int_{\bR^{2n}}|D\psi|^a\,dx .
\end{equation}
\end{theo}
By approximation and Fatou's lemma, the same estimate holds
for every compactly supported $\psi\in W^{1,a}(\bR^{2n})$.

\begin{lem}\label{lem:superlevel}
For $0<r<R<3$, $R-r\le1$ and $K\ge1$, we have
\begin{equation}\label{eq:recurrence}
  \nu\bigl(B_r\cap\{G>4K\}\bigr)\le
  \begin{cases}
    \displaystyle\frac{C}{(R-r)^{\frac{2n}{n-1}}}
    \nu\bigl(B_R\cap\{G>K\}\bigr)^{\frac{n}{n-1}},
    & n\ge3,\\
    \noalign{\vskip 5pt}
    \displaystyle\frac{C}{(R-r)^3}
    \nu\bigl(B_R\cap\{G>K\}\bigr)^{\frac{7}{4}},
    & n=2.
  \end{cases}
\end{equation}
\end{lem}

\begin{proof}
Let $s=2$ if $n\ge3$ and $s=\frac{3}{2}$ if $n=2$. Define $W\ge0$ by
$$
  W^{2(n-1)}\,dx=\chi_{B_r\cap\{G>2K\}}\,d\nu.
$$
By \eqref{growth}, for all $x\in\bR^{2n}$ and $\rho>0$,
\begin{equation}\label{eq:weight-constant}
  \int_{B_\rho(x)}W^{2(n-1)}\,dy\le M_0\rho^2,\qquad
  M_0=\frac{C}{(R-r)^2}\nu\bigl(B_R\cap\{G>K\}\bigr).
\end{equation}
Choose $\eta\in C_c^\infty(B_{\frac{r+R}{2}})$ with $0\le\eta\le1$,
$\eta=1$ on $B_r$ and $|D\eta|\le\frac{C}{R-r}$. For $H>4K$, let
$$
  \psi_H=\eta\left(\min\{G,H\}^{\frac{p_*}{s}-\frac{n}{2}}
                    -(2K)^{\frac{p_*}{s}-\frac{n}{2}}\right)_+.
$$
Since $\log G\in W^{1,2}_{\mathrm{loc}}(B_3)$, we have
$\psi_H\in W^{1,2}_0(B_R)$ and
$$
  \int_{B_R}|D\psi_H|^s\,dx
  \le C\int_{B_{\frac{r+R}{2}}\cap\{G>2K\}}
     G^{p_*-\frac{ns}{2}}\left(\left|D\log G\right|^s+\frac{1}{(R-r)^s}\right)dx.
$$

If $n\ge3$, then $p_*-\frac{ns}{2}=n(n-2)$ and
$G^{n(n-2)}\,dx\le C\,d\nu$.
If $n=2$, then $p_*-\frac{ns}{2}=\frac{1}{2}$ and
$\cU=\frac{1}{4}\Delta u\ge2\sqrt{\lambda}$. Thus
$G^{\frac{1}{2}}\le G^2\le CG\cU$ and by Young's inequality,
\[
  G^{\frac{1}{2}}|D\log G|^{\frac{3}{2}}
  \le (R-r)^{\frac{1}{2}}\left|D\log G\right|^2
     +\frac{G^2}{(R-r)^{\frac{3}{2}}}.
\]
In both cases, \eqref{tail-energy} gives
\begin{align*}
  \int_{B_R}\left|D\psi_H\right|^s\,dx
  &\le C\left(R-r\right)^{2-s}
    \left(\int_{B_{\frac{r+R}{2}}\cap\{G>2K\}}G^{n(n-2)}\left|D\log G\right|^2\,dx
    +M_0\right)\\
  &\le C\left(R-r\right)^{2-s}M_0.
\end{align*}

On $B_r\cap\{4K<G\le H\}$, we have
$$
  W^s\psi_H^s
  \ge c\left(\frac{d\nu}{dx}\right)^{\frac{s}{2(n-1)}}
         G^{p_*-\frac{ns}{2}}
  \ge c\frac{d\nu}{dx},
$$
since $\frac{d\nu}{dx}\le CG^{p_*}$ and
$p_*-\frac{ns}{2}=p_*\left(1-\frac{s}{2(n-1)}\right)$.
Applying \eqref{eq:weighted-sobolev} with $a=s$ and $b=2(n-1)$
and using \eqref{eq:weight-constant}, we obtain
\begin{align*}
  \nu\bigl(B_r\cap\{4K<G\le H\}\bigr)
  &\le C\int_{\bR^{2n}}W^s\psi_H^s\,dx
   \le CM_0^{\frac{s}{2(n-1)}}\int_{B_R}\left|D\psi_H\right|^s\,dx\\
  &\le C(R-r)^{2-s}M_0^{1+\frac{s}{2(n-1)}}\\
  &\le\frac{C}{(R-r)^{\frac{ns}{n-1}}}
       \nu\bigl(B_R\cap\{G>K\}\bigr)^{1+\frac{s}{2(n-1)}}.
\end{align*}
Letting $H\to\infty$ and using the choice of $s$, we obtain \eqref{eq:recurrence}.
\end{proof}

For each $u$ we have $\nu(B_2\cap\{G>K_0\})\to0$ as $K_0\to\infty$.
To prove Theorem~\ref{main} we need to choose $K_0$ independently of $u$.

\begin{lem}\label{lem:initial-tail}
Under the assumptions of Theorem~\ref{main}, for any $K_0\ge8$, we have
\begin{equation}\label{initial-tail}
 \nu\big(B_2\cap\{G>K_0\}\big)\le\frac{C}{(\log K_0)^{\frac{1}{n-1}}},
\end{equation}
where $C$ depends only on $n$, $M$, $\lambda^{-1}$ and $\Lambda$.
\end{lem}

\begin{proof}
Since $\nu(B_3)\le C$, it suffices to prove \eqref{initial-tail} for
$K_0$ sufficiently large. We first prove that for some
$K_0^{-\frac{1}{2}}\le\eps\le \frac{1}{16}$,
\begin{equation}\label{eq:choice-of-scale}
 0\le u_\eps-u\le\frac{C\eps^{2-\frac{2}{n}}}{(\log K_0)^{\frac{1}{p_*}}}
 \qquad\text{in }B_{\frac{5}{2}}.
\end{equation}

Fix $x\in B_{\frac{5}{2}}$ and $0<\eps\le\frac{1}{16}$.
By \eqref{eq:det-mollification}, the radial symmetry of $\rho$ and
$f^{\frac{1}{n}}\in C^{1,1}(B_3)$,
\[
  \bigl(\det H_{\mathbb C}u_\eps\bigr)^{\frac{1}{n}}
  \ge f^{\frac{1}{n}}*\rho_\eps
  \ge f^{\frac{1}{n}}-C\eps^2
  \qquad\text{in }B_{\frac{3}{8}}(x).
\]
Fix $C_1>0$ sufficiently large so that
$v(z)=u_\eps(z)+C_1\eps^2(|z-x|^2-1)$ satisfies
$\det H_{\bC}v\ge f$ in $B_{\frac{3}{8}}(x)$.

Since $B_{\frac{3}{8}}(x)\Subset B_3$ and $(v-u)_+\le u_\eps-u$
on $\ol B_{\frac{1}{4}}(x)$, Lemma~\ref{lem:comparison} with
$R=\frac{1}{8}$ gives
\[
  u_\eps(x)-u(x)\le C_1\eps^2
     +C\int_{\ol B_{\frac{1}{4}}(x)}(u_\eps-u)\,d\omega,
\]
where $\omega$ is supported in $\ol B_{\frac{1}{4}}(x)$ and satisfies
\[
  \omega(\bC^n)\le9,\qquad \omega(B_r(y))\le Cr^2.
\]
By \eqref{eq:mollification-measure} and $\Delta u\le4G$,
\[
  \int_{\ol B_{\frac{1}{4}}(x)}(u_\eps-u)\,d\omega
  \le C\int_0^\eps r^{1-2n}\int_{B_3}G(y)\,\omega(B_r(y))\,dy\,dr.
\]
For $0<r\le\frac{1}{16}$, set
\[
  E_r=\bigl\{y\in B_3\,\big|\,
  r^{\frac{2}{n}}G(y)>(\log K_0)^{-\frac{1}{p_*}}\bigr\}.
\]
By \eqref{eq:ball-mass},
\[\int_{B_3}\omega(B_r(y))\,dy\le |B_r|\,\omega(\bC^n)\le Cr^{2n}.\]
Hence
\begin{eqnarray*}
  \int_{B_3}G(y)\omega(B_r(y))\,dy
  &=&\int_{B_3\setminus E_r}G(y)\omega(B_r(y))\,dy
          +\int_{E_r}G(y)\omega(B_r(y))\,dy\\*
  &\le&\frac{1}{r^{\frac{2}{n}}(\log K_0)^{\frac{1}{p_*}}}
       \int_{B_3\setminus E_r}\omega(B_r(y))\,dy
       +Cr^2\int_{E_r}G(y)\,dy\\*
  &\le&\frac{Cr^{2n-\frac{2}{n}}}{(\log K_0)^{\frac{1}{p_*}}}+Cr^2\int_{E_r}G(y)\,dy.
\end{eqnarray*}
The right-hand side is independent of $\omega$. Hence
\[
  \sup_{B_{\frac{5}{2}}}(u_\eps-u)
  \le C\eps^2+\frac{C\eps^{2-\frac{2}{n}}}{(\log K_0)^{\frac{1}{p_*}}}
     +C\int_0^\eps r^{3-2n}\int_{E_r}G(y)\,dy\,dr.
\]
Dividing by $\eps^{2-\frac{2}{n}}$ and integrating with respect to
$\frac{d\eps}{\eps}$, we obtain by Tonelli's theorem
\begin{align*}
  \int_{K_0^{-\frac{1}{2}}}^{\frac{1}{16}}
  \frac{\sup_{B_{\frac{5}{2}}}(u_\eps-u)}{\eps^{2-\frac{2}{n}}}
  \frac{d\eps}{\eps}
  &\le C(\log K_0)^{1-\frac{1}{p_*}}
       +C\int_0^{\frac{1}{16}}r^{1-2n+\frac{2}{n}}
          \int_{E_r}G(y)\,dy\,dr\\*
  &\le C(\log K_0)^{1-\frac{1}{p_*}}
       \left(1+\int_{B_3}G^{p_*}\,dy\right)
  \le C(\log K_0)^{1-\frac{1}{p_*}}.
\end{align*}
Indeed, for a.e. $y\in B_3$,
\[
  \int_0^{\frac{1}{16}}\chi_{E_r}(y)\,r^{1-2n+\frac{2}{n}}\,dr
  \le\int_{\bigl((\log K_0)^{\frac{1}{p_*}}G(y)\bigr)^{-\frac{n}{2}}}^{\infty}
        r^{-1-\frac{2(p_*-1)}{n}}\,dr
  =\frac{n(\log K_0)^{1-\frac{1}{p_*}}G(y)^{p_*-1}}{2(p_*-1)}.
\]
Since $\int_{K_0^{-\frac{1}{2}}}^{\frac{1}{16}}\frac{d\eps}{\eps}
\ge c\log K_0$ for large $K_0$, this proves \eqref{eq:choice-of-scale}.

Fix such an $\eps$. Since $\rho>0$ on $B_{\frac{3}{4}}$,
for $\frac{\eps}{2}\le r\le\frac{5\eps}{8}$,
\[
  k_\eps(r)\ge\int_{B_{\frac{3}{4}}\setminus B_{\frac{5}{8}}}
  \rho(\xi)\,d\xi\ge c_n>0.
\]
By \eqref{eq:mean} and \eqref{eq:choice-of-scale}, for $x\in B_{\frac{5}{2}}$,
\begin{align*}
  \eps^2\Delta u_{\frac{\eps}{2}}(x)
  &\le C\eps^{2-2n}\int_{B_{\frac{\eps}{2}}(x)}\Delta u\,dy\\
  &\le C\int_{\frac{\eps}{2}}^{\frac{5\eps}{8}}r^{1-2n}
          \int_{B_r(x)}\Delta u\,dy\,dr\\
  &\le C(u_\eps(x)-u(x))
   \le C\frac{\eps^{2-\frac{2}{n}}}{(\log K_0)^{\frac{1}{p_*}}}.
\end{align*}
By \eqref{eq:det-mollification} and $f\ge\lambda$, we also have
$\det H_{\bC}u_{\frac{\eps}{2}}\ge\lambda$. Hence
\[
 H_{\mathbb C}u_{\frac{\eps}{2}}\ge c\eps^{2-\frac{2}{n}}(\log K_0)^{\frac{1}{n}}I,
\]
which implies
\[\cL_u u_{\frac{\eps}{2}}
  \ge c\eps^{2-\frac{2}{n}}(\log K_0)^{\frac{1}{n}}\cU.\]

Choose $0\le\eta\le1$ in $C_c^\infty(B_{\frac{5}{2}})$ equal to one on $B_2$.
By \eqref{eq:choice-of-scale} and $u\le u_{\frac{\eps}{2}}\le u_\eps$, we have
\[
 1\le w:=2+\kappa\frac{(\log K_0)^{\frac{1}{p_*}}}{\eps^{2-\frac{2}{n}}}
 \left(u-u_{\frac{\eps}{2}}\right)\le2
\]
in $B_{\frac{5}{2}}$ for a fixed sufficiently small $\kappa>0$. Since $\cL_u u=nf$
and $\frac{1}{p_*}+\frac{1}{n}=\frac{1}{n-1}$,
we have
\[\cL_u w
  =\kappa\frac{(\log K_0)^{\frac{1}{p_*}}}{\eps^{2-\frac{2}{n}}}
    \left(nf-\cL_u u_{\frac{\eps}{2}}\right)
    \le C\frac{(\log K_0)^{\frac{1}{p_*}}}{\eps^{2-\frac{2}{n}}}
    -c(\log K_0)^{\frac{1}{n-1}}\cU.
\]
By Cauchy's inequality and $1\le w\le2$,
\begin{equation}\label{upp-b}
\begin{aligned}
  \cL_u(\eta^2\sqrt w)
  &=\frac{\eta^2}{2\sqrt w}\cL_u w+\sqrt w\,\cL_u(\eta^2)
    +\frac{2\eta}{\sqrt w}\operatorname{Re}
    \sum_{i,j}U^{i\bar j}\eta_i w_{\bar j}
    -\frac{\eta^2}{4w^{\frac{3}{2}}}
    \sum_{i,j}U^{i\bar j}w_iw_{\bar j}\\
  &\le\frac{\eta^2}{2\sqrt w}\cL_u w+C\cU\\
  &\le C\frac{(\log K_0)^{\frac{1}{p_*}}}{\eps^{2-\frac{2}{n}}}\eta^2
    -c(\log K_0)^{\frac{1}{n-1}}\eta^2\cU+C\cU.
\end{aligned}
\end{equation}

Put $\Phi(t)=(t-\frac{K_0}{2})_+^{(n-1)^2}$. We use $G_\tau$ in place of
$G$ for the moment. By \eqref{eq:discrete-trace} and the proof of
Lemma~\ref{lem:limit-energy}, $\cL_u\Phi(G_\tau)\ge0$ in distributions.
Indeed, for fixed $\tau$, $G_\tau$ is bounded in $B_{\frac{5}{2}}$.
We can therefore approximate $\Phi$ on the range of $G_\tau$ by
smooth nondecreasing convex functions, and $\Phi(G_\tau)\cU\in L^2(B_{\frac{5}{2}})$.
By the Sobolev embedding $Du\in L^4_{\mathrm{loc}}(B_3)$, whence
$\eta^2\sqrt w\in W^{2,2}_0(B_{\frac{5}{2}})$. By approximation with
nonnegative functions in $C_c^\infty(B_{\frac{5}{2}})$, we have
\[
\int_{B_{\frac{5}{2}}}\Phi(G_\tau)\cL_u\left(\eta^2\sqrt w\right)\,dx\geq 0.
\]
Since $G_\tau\to G$ in $L^{p_*}(B_{\frac{5}{2}})$, we have
$\Phi(G_\tau)\to\Phi(G)$ in $L^{\frac{n}{n-1}}(B_{\frac{5}{2}})$.
Using \eqref{upp-b} and letting $\tau\to0$,
we obtain, as $\cU\in L^n(B_{\frac{5}{2}})$,
\[
 (\log K_0)^{\frac{1}{n-1}}\int_{B_2}\Phi(G)\,\cU\,dx
 \le C\frac{(\log K_0)^{\frac{1}{p_*}}}{\eps^{2-\frac{2}{n}}}
 \int_{B_{\frac{5}{2}}}\Phi(G)\,dx+C\int_{B_{\frac{5}{2}}}\Phi(G)\,\cU\,dx.
\]
Since $G-\frac{K_0}{2}\ge \frac{G}{2}$ on $\{G>K_0\}$, we have
\[
  2^{-(n-1)^2}\chi_{\{G>K_0\}}\,d\nu
  \le \Phi(G)\cU\,dx\le d\nu.
\]
Moreover, since $\Phi(G)$ vanishes on $\{G\le \frac{K_0}{2}\}$ and
$\eps\ge K_0^{-\frac{1}{2}}$,
\[
  \frac{\Phi(G)}{\eps^{2-\frac{2}{n}}}
  \le CK_0^{1-n}\eps^{-2+\frac{2}{n}}G^{p_*}
  \le CK_0^{-\frac{(n-1)^2}{n}}G^{p_*}.
\]
Combining these estimates with the preceding inequality, we obtain
\[
  (\log K_0)^{\frac{1}{n-1}}\nu(B_2\cap\{G>K_0\})
  \le C\left(\int_{B_3}G^{p_*}\,dx+\nu(B_3)\right)
  \le C.
\]
This proves \eqref{initial-tail}.
\end{proof}

\begin{proof}[{\it Proof of Theorem~\ref{main}}]
Fix $q>p_*$ and allow $C$ to depend also on $q$.
For $K_0\ge8$ and $j=0,1,\ldots$, put
\[
  K_j=4^jK_0,\qquad r_j=\frac{3}{2}+\frac{1}{2^{j+1}},\qquad
  Y_j=\nu(B_{r_j}\cap\{G>K_j\}).
\]
Since $r_j-r_{j+1}=2^{-j-2}$, both cases of \eqref{eq:recurrence} give
\[
  Y_{j+1}\le C_2\,8^jY_j^{1+\frac{1}{n}}
  \qquad\text{if }Y_j\le1,
\]
where $C_2$ is independent of $j$ and $K_0$. By \eqref{initial-tail},
we can choose $K_0$ depending only on $n$, $q$, $M$, $\lambda^{-1}$
and $\Lambda$ such that
\[
  Y_0\le1,\qquad C_2Y_0^{\frac{1}{n}}\le8^{-q}.
\]
We claim that $Y_j\le8^{-qj}Y_0$ for all $j\ge0$. This is clear for
$j=0$. If it holds for $j$, then $Y_j\le1$ and
\[
  Y_{j+1}\le C_2\,8^j\left(8^{-qj}Y_0\right)^{1+\frac{1}{n}}
  \le 8^{-q(j+1)}Y_0\,8^{j(1-\frac{q}{n})}
  \le 8^{-q(j+1)}Y_0,
\]
since $q>p_*\ge n$.

Since $0\le\Delta u\le4G$ and $d\nu\ge c\,dx$ by \eqref{algebra},
integrating over $\{G\le K_0\}$ and $\{K_j<G\le K_{j+1}\}$,
we obtain
\begin{equation*}
 \int_{B_{\frac{3}{2}}}(\Delta u)^q\,dx
 \le CK_0^q+C\sum_{j=0}^\infty K_{j+1}^q Y_j
 \le CK_0^q\left(1+\sum_{j=0}^\infty 2^{-qj}\right)\le C.
\end{equation*}

It follows from the interior $W^{2,q}$ estimate for the Laplacian
and the Sobolev embedding that
$$
 \left\|u\right\|_{W^{2,q}(B_{\frac{5}{4}})}
 \le C\bigl(\left\|\Delta u\right\|_{L^q(B_{\frac{3}{2}})}+\left\|u\right\|_{L^q(B_3)}\bigr)\le C
$$
for this fixed $q$. Take $q=n(n+1)$ so that all the constants
depend only on $n$, $M$, $\lambda^{-1}$ and $\Lambda$.
By the theorem of B{\l}ocki and Dinew \cite[pp.~411--412]{BD}, we obtain
$\|\Delta u\|_{L^\infty(B_{\frac{9}{8}})}\le C$.
Thus $cI\le H_{\bC}u\le CI$ a.e. in $B_{\frac{9}{8}}$, since $f\ge\lambda$.
In particular,
\[
 \inf_{cI\le A\le CI}
 \left\{\log\det A+\operatorname{tr}(A^{-1}H_{\bC}u)-n\right\}
 =\log f\qquad\text{a.e. in } B_{\frac{9}{8}},
\]
where $A$ ranges over Hermitian matrices. The operator on the left is
concave and uniformly elliptic in the real Hessian. Since $q>2n$,
$u$ is also a viscosity solution. The interior Evans--Krylov
estimate~\cite{CC} now gives
$$
 \|u\|_{C^{2,\alpha_0}(B_1)}\le C,
$$
where $\alpha_0\in(0,1)$ and $C$ depend only on $n$, $M$,
$\lambda^{-1}$ and $\Lambda$.

If $f$ is smooth, applying the preceding estimate on smaller
balls and then using the interior Schauder estimates gives
$u\in C^\infty(B_3)$.
\end{proof}

\section{Subcritical regularity estimates}\label{sec:holder}

\hypersetup{bookmarksdepth=3}
\begin{proof}[{\it Proof of Theorem~\ref{thm:sobolev}}]
\let\savedSquare\qedsymbol\renewcommand{\qedsymbol}{\hyperref[thm:sobolev]{\savedSquare}}
\leavevmode\pdfbookmark[2]{Proof of Theorem \ref*{thm:sobolev}}{s5.proof}
Set $h=f^{\frac{1}{n}}$, $\theta=2-\frac{2(n-1)}{p}$
and $p'=\frac{p}{p-1}$. Let
\[
  N=\|u\|_{W^{2,p}(B_3)}+
  \begin{cases}
    [h]_{C^{0,\alpha}(B_3)} & \text{in (i)},\\[4pt]
    \|Dh\|_{L^\infty(B_3)} & \text{in (ii)},\\[4pt]
    [Dh]_{C^{0,\beta}(B_3)} & \text{in (iii)}.
  \end{cases}
\]
Throughout the proof, $C$ denotes a positive constant
depending only on $n$ and $p$.

Fix $x\in B_{\frac{3}{2}}$ and $0<\eps<R\le\frac{1}{8}$.
Let $\omega$ be a nonnegative measure supported in $\ol B_{2R}(x)$
satisfying \eqref{eq:measure-growth}. By \eqref{eq:ball-mass} and
\eqref{eq:measure-growth}, for $0<r\le1$,
\begin{equation}\label{meas}
\begin{aligned}
  \int_{B_3}\omega(B_r(z))\,dz
  &\le |B_r|\,\omega(\bC^n)\le Cr^{2n},\\
  \left\|\omega(B_r(\cdot))\right\|_{L^{p'}(B_3)}
  &\le C\left(\frac{r^2}{R^2}\right)^{\frac{1}{p}}r^{\frac{2n}{p'}}
  =CR^{-\frac{2}{p}}r^{2n-2+\theta}.
\end{aligned}
\end{equation}

To obtain the little-$o$ estimates in parts \textup{(i)} and
\textup{(iii)} of Remark~\ref{rem:little-o}, we introduce a
truncation parameter $A\ge0$. Using
$\Delta u\le A+(\Delta u-A)_+$, \eqref{eq:mollification-measure},
\eqref{meas} and H\"older's inequality, we obtain
\begin{equation}\label{eq:holder-tail}
\begin{aligned}
  \int_{\ol B_{2R}(x)}(u_\eps-u)\,d\omega
  &\le C\int_0^\eps r^{1-2n}\int_{B_3}\Delta u(z)\,\omega\left(B_r(z)\right)dz\,dr\\
  &\le CA\eps^2+CR^{-\frac{2}{p}}\eps^\theta
          \left\|(\Delta u-A)_+\right\|_{L^p(B_3)}.
\end{aligned}
\end{equation}

Let $b=0$ in (i) and (iii), and $|b|=\eps$ in (ii). Put
\[
  w(z)=u_\eps(z+b)+2N\eps^\theta\bigl(|z-x|^2-9R^2\bigr).
\]
By \eqref{eq:det-mollification} and the assumption on $h$,
\[
  (\det H_{\bC}w)^{\frac{1}{n}}
  \ge(h*\rho_\eps)(z+b)+2N\eps^\theta\ge h(z)
\]
in $B_{3R}(x)$.
In (iii) we used Taylor's formula and $\int_{B_1}\xi\rho(\xi)\,d\xi=0$.
Applying Lemma~\ref{lem:comparison} to $w$ and using \eqref{eq:holder-tail},
we obtain for some $\omega$ as above
\begin{equation}\label{eq:pointwise-mollification}
\begin{aligned}
  u_\eps(x+b)-u(x)
  &\le CNR^2\eps^\theta+CA\eps^2
       +CR^{-\frac{2}{p}}\eps^\theta\left\|(\Delta u-A)_+\right\|_{L^p(B_3)}\\
  &\quad+C\int_{\ol B_{2R}(x)}\left|u_\eps(y+b)-u_\eps(y)\right|\,d\omega(y).
\end{aligned}
\end{equation}

\leavevmode\pdfbookmark[3]{Estimates for the function and its gradient}{s5.holder}
We first prove (i) and (iii). Since $b=0$, taking $A=0$ and $R=\frac{1}{8}$
in \eqref{eq:pointwise-mollification} gives $0\le u_\eps-u\le CN\eps^\theta$
in $B_{\frac{3}{2}}$. Moreover, for fixed $u$,
\[
  \limsup_{\eps\to0}\frac{\sup_{B_{\frac{3}{2}}}(u_\eps-u)}{\eps^\theta}
  \le CNR^2+CR^{-\frac{2}{p}}\left\|(\Delta u-A)_+\right\|_{L^p(B_3)}.
\]
Letting first $A\to\infty$ and then $R\to0$, we get
$u_\eps-u=o(\eps^\theta)$ uniformly in $B_{\frac{3}{2}}$.

\leavevmode\pdfbookmark[3]{Derivatives at successive scales}{s5.scales}
We now deduce the desired H\"older estimates by a standard
dyadic argument. Let $(k,\gamma)=(0,\alpha)$ in (i) and $(k,\gamma)=(1,\beta)$
in (iii), so that $\theta=k+\gamma$.
Using $u_{2s}*\rho_s=u_s*\rho_{2s}$, we write
\[
  u_s-u_{2s}=(u-u_{2s})*\rho_s+(u_s-u)*\rho_{2s}.
\]
Thus, for $j\in\{k,\,k+1\}$ and $0<s<\frac{1}{16}$, we have
\[
  s^{j-\theta}\|D^j(u_s-u_{2s})\|_{L^\infty(B_1)}
  \le C\frac{\sup_{B_{\frac{3}{2}}}(u_{2s}-u)}{s^\theta}
  \le CN.
\]
Since $\gamma>0$, the sequence $D^ku_{2^{-i}\eps}$ converges uniformly
in $B_1$. Its limit is $D^ku$ by convergence in distributions. Summing over decreasing dyadic scales, we obtain for
$0<\eps<\frac{1}{16}$,
\begin{align*}
  \frac{\|D^ku-D^ku_\eps\|_{L^\infty(B_1)}}{\eps^\gamma}
  \le\sum_{i\ge1}
    \frac{\|D^k(u_{2^{-i}\eps}-u_{2^{1-i}\eps})\|_{L^\infty(B_1)}}{\eps^\gamma}\le CN\sum_{i\ge1}2^{-i\gamma}\le CN.
\end{align*}
For the next derivative, we sum over increasing dyadic scales.
Since $\|u_s\|_{C^2(B_1)}\le CN$ for
$\frac{1}{16}\le s\le\frac{1}{8}$, we have
\begin{align*}
  \eps^{1-\gamma}\left\|D^{k+1}u_\eps\right\|_{L^\infty(B_1)}
  &\le CN\eps^{1-\gamma}
    +\eps^{1-\gamma}\!\!\sum_{\substack{i\ge0\\2^i\eps<\frac{1}{16}}}
      \left\|D^{k+1}(u_{2^i\eps}-u_{2^{i+1}\eps})\right\|_{L^\infty(B_1)}\\
  &\le CN\bigg(\eps^{1-\gamma}+\sum_{i\ge0}2^{-i(1-\gamma)}\bigg)
  \le CN.
\end{align*}

For fixed $u$, it also follows that
$s^{j-\theta}\|D^j(u_s-u_{2s})\|_{L^\infty(B_1)}\to0$ as $s\to0$.
Hence, by dominated convergence, the left-hand sides of the two
preceding estimates tend to zero as $\eps\to0$.
Taking $\eps=\frac{1}{32}$ gives $\|u\|_{C^k(B_1)}\le CN$.
For $x,y\in B_1$ with $0<\eps=|x-y|<\frac{1}{16}$,
\[
  \frac{|D^ku(x)-D^ku(y)|}{\eps^\gamma}
  \le 2\frac{\|D^ku-D^ku_\eps\|_{L^\infty(B_1)}}{\eps^\gamma}
       +\eps^{1-\gamma}\|D^{k+1}u_\eps\|_{L^\infty(B_1)}.
\]
This proves (i), (iii) and the corresponding estimates in Remark~\ref{rem:little-o}.

\leavevmode\pdfbookmark[3]{The logarithmic estimate}{s5.endpoint}
We now prove (ii). In this case $p=2(n-1)$ and $\theta=1$.
Let $x,x+b\in B_1$ and $0<\eps=|b|<R=\frac{1}{8}$.
Since $B_s(y+tb)\subset B_{2s}(y)$ for $0\le t\le1$ and
$\eps\le s\le\frac{1}{2}$, we have, for $y\in\ol B_{2R}(x)$,
\begin{align*}
  \left|\frac{\p}{\p s}Du_s\left(y+tb\right)\right|
  =\left|\int_{B_1}D^2u\left(y+tb-s\xi\right)\xi\rho(\xi)\,d\xi\right|\le Cs^{-2n}\int_{B_{2s}(y)}\left|D^2u(z)\right|\,dz.
\end{align*}
Since $\|Du_{\frac{1}{2}}\|_{L^\infty(B_2)}\le CN$, integrating in $s$ and setting $r=2s$ gives
\[
  \frac{|u_\eps(y+b)-u_\eps(y)|}{\eps}
  \le\sup_{0\le t\le1}\left|Du_\eps(y+tb)\right|
  \le CN+C\int_\eps^1 r^{-2n}\int_{B_r(y)}|D^2u(z)|\,dz\,dr.
\]
Taking $A=0$ in \eqref{eq:pointwise-mollification} and using $u\le u_\eps$,
we obtain by Fubini's theorem
\[
  \frac{u(x+b)-u(x)}{\eps}
  \le CN+C\int_{B_3}\left|D^2u(z)\right|K_\eps(z)\,dz,
\]
where, for the measure $\omega$ in \eqref{eq:pointwise-mollification},
we set
\[
  K_s(z)=\int_s^1\frac{\omega(B_r(z))}{r^{2n}}\,dr,
  \qquad 0<s\le1.
\]
By \eqref{eq:measure-growth} and \eqref{meas},
\[
  K_s(z)\le C\int_s^1 r^{2-2n}\,dr\le Cs^{3-2n},
  \qquad \int_{B_3}K_s(z)\,dz\le C.
\]
Since $(2n-3)(p'-1)=1$, we have
\begin{equation*}
\begin{aligned}
  \int_{B_3}K_\eps^{p'}\,dz
  &=-\int_\eps^1\int_{B_3}\frac{\p}{\p s}K_s(z)^{p'}\,dz\,ds\\
  &=p'\int_\eps^1\int_{B_3}K_s(z)^{p'-1}
      \frac{\omega(B_s(z))}{s^{2n}}\,dz\,ds\\
  &\le C\int_\eps^1\frac{ds}{s}=C\log\frac{1}{\eps}.
\end{aligned}
\end{equation*}
For $T\ge0$, using $|D^2u|\le T+(|D^2u|-T)_+$ and interchanging
$x$ and $x+b$, we obtain
\[
  \frac{|u(x+b)-u(x)|}{\eps}
  \le C(N+T)+C\left(\log\frac{1}{\eps}\right)^{\frac{1}{p'}}\cdot\left\|\left(|D^2u|-T\right)_+\right\|_{L^p(B_3)}.
\]
Taking $T=0$ gives (ii) for $\eps<\frac{1}{8}$, since
$\frac{1}{p'}=1-\frac{1}{p}$. For $\frac{1}{8}\le\eps\le\frac{1}{2}$,
divide the segment into eight equal parts.
Finally, for fixed $u$,
\[
  \varlimsup_{\eps\to0}\sup_{\substack{x,\,x+b\in B_1\\  |b|=\eps}}
  \frac{|u(x+b)-u(x)|}{\eps\left(\log\frac{1}{\eps}\right)^{\frac{1}{p'}}}
  \le C\left\|(|D^2u|-T)_+\right\|_{L^p(B_3)}.
\]
Letting $T\to\infty$ proves \textup{(ii)} of Remark~\ref{rem:little-o}.
\end{proof}

\end{document}